\documentclass[11pt,a4paper,reqno]{amsart}

\usepackage[T1]{fontenc}
\usepackage{lmodern}
\usepackage{amsmath,amssymb,mathtools}
\usepackage[final,expansion=false]{microtype}
\usepackage[a4paper,textwidth=140mm,textheight=220mm,centering,
            headheight=14pt,headsep=15pt]{geometry}
\usepackage[hidelinks,pdfencoding=auto,psdextra]{hyperref}
\hypersetup{
  pdftitle={Minimizing the variance: from invariant measures to fixed points},
  pdfauthor={Andrzej Wi\'{s}nicki},
  pdfsubject={Nonlinear fixed point theorems for semitopological semigroups}
}

\newtheorem{mainthm}{Theorem}

\newtheorem{theorem}{Theorem}[section]
\newtheorem{lemma}[theorem]{Lemma}
\newtheorem{corollary}[theorem]{Corollary}
\theoremstyle{remark}
\newtheorem{remark}[theorem]{Remark}
\numberwithin{equation}{section}
\newcommand{\R}{\mathbb R}
\newcommand{\Prob}{\mathcal P}
\newcommand{\ws}{weak$^{\ast}$}
\newcommand{\wlim}{\mathop{\mathrm{w}^\ast\text{-}\mathrm{lim}}\displaylimits}
\newcommand{\N}{\mathcal N}
\newcommand{\D}{\mathcal D}
\newcommand{\cl}[1]{\overline{#1}}
\newcommand{\norm}[1]{\lVert #1\rVert}
\newcommand{\abs}[1]{\lvert #1\rvert}
\DeclareMathOperator{\co}{co}
\DeclareMathOperator{\Fix}{Fix}
\DeclareMathOperator{\diam}{diam}
\DeclareMathOperator{\Lip}{Lip}
\DeclareMathOperator{\Var}{Var}
\DeclareMathOperator{\supp}{supp}
\newcommand{\ext}{\mathcal E}
\allowdisplaybreaks[1]
\title[From invariant measures to fixed points]{Minimizing the variance:\\
from invariant measures to fixed points}
\author{Andrzej Wi\'{s}nicki}
\address{Department of Applied Mathematics and Computer Science,
	University of Life Sciences in Lublin, 20-950 Lublin, Poland}
		\email{andrzej.wisnicki@up.edu.pl}

\begin{document}

\begin{abstract}
We prove Lau's conjecture. A semitopological semigroup $S$ is left amenable if and only if
every nonexpansive and jointly \ws\ continuous action of $S$ on a
nonempty \ws\ compact convex subset $K$ of a dual Banach space has
a common fixed point. Moreover, the set of common fixed points is a
nonexpansive retract of $K$. The idea of the proof is to minimize,
over all $S$-invariant Radon probability measures on $K$, the supremum
of the variances of the \ws\ continuous real-valued nonexpansive
functions on $K$. For left reversible semitopological semigroups we
prove a similar result for separately weakly continuous actions
on weakly compact convex subsets of locally convex spaces. In
particular, $WAP(S)$ has a left invariant mean whenever $S$ is left
reversible. We also give a characterization of amenable locally compact
groups in terms of equivariant extensions of Lipschitz mappings.
\end{abstract}

\maketitle

\section{Introduction}\label{sec:intro}

Suppose that a group $G$ acts by weakly continuous isometries on a
nonempty weakly compact convex subset $K$ of a Banach space. It follows
from the nonlinear version of the Ryll-Nardzewski theorem
\cite[Theorem~B]{Wis20} that there is a common fixed point for $G$ in
$K$. What happens if we replace the weak topology by the \ws\ topology
and consider \ws\ compact convex subsets of dual Banach spaces? By
considering the action of $G$ on the set of means on $\ell^\infty(G)$
one sees that, for a discrete group $G$ to have this property, it is
necessary that $G$ be amenable. We shall show that this condition is
also sufficient.

A much more general problem was posed by \mbox{A.~T.-M.~Lau} (see
\cite{Lau76} for the discrete case and \cite{Lau91} for the general
case). It concerns a nonlinear counterpart of the well-known
Day--Mitchell characterization of left amenable semitopological
semigroups in terms of fixed points of affine mappings
\cite{Day,Mitchell}. Let us recall some notation.

A nonempty semigroup $S$ endowed with a Hausdorff topology is said to be a
\textit{semitopological semigroup} if the mappings $s\mapsto ts$ and
$s\mapsto st$ are continuous for each $t\in S$. Denote by $C(S)$ the
Banach space of all bounded continuous real-valued functions on $S$
with the supremum norm and put
\[
                 L_s f(t)=f(st)
         \qquad (s,t\in S,\ f\in C(S)).
\]
By $LUC(S)$ we denote the subspace of $C(S)$ consisting of all
functions $f$ for which the mapping $S\ni s\mapsto L_s f\in C(S)$ is
continuous when $C(S)$ is endowed with the norm topology. Let $Y$ be a
left translation invariant subspace of $C(S)$ containing the constant
functions. A \textit{mean} on $Y$ is a positive linear functional
$m\in Y^\ast$ such that $m(1)=1$ or, equivalently, a functional
$m\in Y^\ast$ such that $\norm{m}=m(1)=1$. A mean $m$ is
\textit{left invariant} if $m(L_s f)=m(f)$ for every $s\in S$ and
$f\in Y$. A semitopological semigroup $S$ is said to be \textit{left
amenable} if $LUC(S)$ has a left invariant mean (LIM for short).

By an action of $S$ on a set $K$ we mean a mapping
$S\times K\ni(s,x)\mapsto sx\in K$ such that $(st)x=s(tx)$ for every
$s,t\in S$ and $x\in K$. In the case of a group we assume, as usual,
that $ex=x$, where $e$ is the identity of the group. Denote by
\[
             \Fix(S)=\{x\in K:sx=x\text{ for every }s\in S\}
\]
the set of common fixed points of $S$. An action of $S$ on a subset
$K$ of a Banach space is called \textit{nonexpansive} if
$\norm{sx-sy}\leq\norm{x-y}$ for every $s\in S$ and $x,y\in K$.
More generally, if $K$ is a subset of a locally convex space $X$
and $\N$ is a family of seminorms on $X$, the action
is said to be $\N$-\textit{nonexpansive} (or briefly,
\textit{nonexpansive} if $\N$ is fixed) if $\N$ is fixed) if
$p(sx-sy)\leq p(x-y)$ for every $p\in\N$, $s\in S$ and $x,y\in K$.
All locally convex spaces considered in this paper are Hausdorff.

Our first result reads as follows.

\begin{mainthm}\label{thm:A}
For a semitopological semigroup $S$ the following conditions are
equivalent.
\begin{enumerate}
\item[\textup{(i)}] $S$ is left amenable.
\item[\textup{(ii)}] Whenever $S\times K\to K$ is a nonexpansive and
jointly continuous action on a nonempty \ws\ compact convex subset $K$
of the dual $E^\ast$ of a Banach space $E$, where $K$ is endowed with
the \ws\ topology, there is a common fixed point for $S$ in $K$.
\item[\textup{(iii)}] For every action as in \textup{(ii)}, $\Fix(S)$
is a nonempty nonexpansive retract of $K$.
\end{enumerate}
\end{mainthm}

The implication \textup{(i)}$\Rightarrow$\textup{(ii)} gives an
affirmative answer to Lau's problem (see also \cite[Question~1]{LZ12}
and \cite[Problem~1]{LZ18}). Partial solutions were obtained by Lau and
Zhang \cite[Theorem~6.2]{LZ12} for norm-separable sets $K$, by
Borzdy\'{n}ski and the author \cite{BW} for commutative semigroups and
in \cite[Theorem~1]{Wis24} for sets with the Radon--Nikod\'{y}m
property. Recently, Borzdy\'{n}ski \cite{Bor} proved the conjecture
for elementary amenable groups and finite left amenable semigroups.
In the former case one can even replace $K$ by a \ws\ closed
nonexpansive retract of $K$. In the latter case neither \ws\ closedness
of the retract nor \ws\ continuity of the mappings is needed.

Let us recall briefly the argument used in \cite{Wis24}. Let $F$
be a minimal nonempty \ws\ compact $S$-invariant subset of $K$ and
let $\mu$ be an $S$-invariant Radon probability measure on $F$.
It follows from \cite[Lemma~1]{Wis24} that in order to prove that $F$
is norm compact it suffices to find \emph{one} $x\in F$ such that
\[
       \mu(\{y\in F:\norm{x-y}<\varepsilon\})>0
                    \quad\text{for every }\varepsilon>0,
\]
i.e., $\supp_{\norm{\cdot}}(\mu)\ne\emptyset$. If $K$ has the
Radon--Nikod\'{y}m property, one can take for $x$ a point of continuity
of the identity mapping from $(\supp(\mu),\mathrm{weak}^\ast)$ into
$(\supp(\mu),\norm{\cdot})$.

Notice that in general $\supp_{\norm{\cdot}}(\mu)$ may be empty
(see \cite[Question~1]{Wis24}). To see this, let $K$ be the closed
unit ball of $\ell^\infty=(\ell^1)^\ast$ and let the compact group
$G=\{-1,1\}^{\mathbb N}$ act on $K$ by coordinatewise multiplication.
The action is jointly \ws\ continuous since the \ws\ topology on $K$
coincides with the topology of coordinatewise convergence. Since $G$
acts transitively on $F=\{-1,1\}^{\mathbb N}$, $F$ is a minimal nonempty
\ws\ compact $G$-invariant subset of $K$. If $\mu$ is the normalized
Haar measure on $G$, then $\mu$ is $G$-invariant on $F$ and
$\supp(\mu)=F$, whereas
$\supp_{\norm{\cdot}}(\mu)=\emptyset$ since $\norm{x-y}=2$ for
distinct $x,y\in F$ and $\mu(\{x\})=0$ for each $x\in F$.

Of course, in this example the barycenter of $\mu$ is a fixed point
of $G$ in $K$, as is always the case for affine actions. Recall,
however, that even a surjective isometry of a convex set need not
preserve midpoints. For instance, passage to the generalized inverse
is a surjective isometry of the set of nondecreasing functions from
$[0,1]$ into $[0,1]$ in $L^1[0,1]$ (see \cite[Section~2]{GTV}). It interchanges the constant functions $0$ and $1$ and maps
their midpoint to $\chi_{[1/2,1]}$.

In the proof of Theorem~\ref{thm:A} we consider \emph{all}
$S$-invariant Radon probability measures on $K$ and choose a measure
$\mu$ for which
\[
                v=\sup_f\left\{\int_K f^2\,d\mu-
                       \left(\int_K f\,d\mu\right)^2\right\}
\]
is the smallest possible. Here $f$ runs over all \ws\ continuous
real-valued nonexpansive functions on $K$. Fix $a\in K$. By
averaging the image of $\mu$ under the mapping $x\mapsto(1-t)x+ta$
we shall show that
\[
               v\leq(1-t)^2v+t^2(\diam K)^2\qquad(0<t<1).
\]
It follows that $v=0$ and consequently $\mu$ is concentrated at one
point.

Our second result concerns left reversible semigroups. Recall that a
semitopological semigroup $S$ is \textit{left reversible} if any two
nonempty closed right ideals of $S$ have a nonempty intersection or,
equivalently, if $\cl{aS}\cap\cl{bS}\ne\emptyset$ for every $a,b\in S$.

\begin{mainthm}\label{thm:B}
Let $S$ be a left reversible semitopological semigroup and let $K$ be
a nonempty weakly compact convex subset of a locally convex space
$(X,\tau)$ whose topology is determined by a family $\N$ of seminorms.
If $S\times K\to K$ is an $\N$-nonexpansive and separately continuous
action, where $K$ is endowed with the weak topology, then there is a
fixed point of $S$ in $K$. Moreover, $\Fix(S)$ is an $\N$-nonexpansive
retract of $K$.
\end{mainthm}

The fixed point assertion of Theorem~\ref{thm:B} was proved by Hsu
\cite{Hsu} for discrete semigroups acting on weakly compact convex
subsets of Banach spaces. For metrizable semigroups and jointly
weakly continuous actions see \cite[Theorem~5.4]{LZ08}.
Theorem~\ref{thm:B} answers Open Problem~5.7 in
\cite{LY}. In particular, we obtain that $WAP(S)$ has a LIM for
every left reversible semitopological semigroup $S$ (see
\cite[Open Problem~5.5]{LY} and \cite{Salame}).

In both Theorems~\ref{thm:A} and~\ref{thm:B} we show that the \ws\
closed convex hull of the orbit of \emph{each} Radon probability
measure on $K$ contains an $S$-invariant measure. In the case of
Theorem~\ref{thm:A} this follows easily from the existence of a LIM
on $LUC(S)$. In the case of Theorem~\ref{thm:B} we shall first show
that a minimal nonempty weakly compact subset $B$ of $K$ satisfying
$B\subseteq sB$ for every $s\in S$ is totally bounded with respect to
each $p\in\N$. If we are interested only in the existence of a fixed
point, we can at this stage apply an argument of DeMarr \cite{DeMarr}
(see Remark~\ref{rem:center}).

In the last section we give an application of Theorem~\ref{thm:A} to
the problem of extending Lipschitz mappings. Suppose that a locally
compact Hausdorff group $G$ acts continuously by isometries on a metric
space $(X,d)$ and by isometries on a nonempty \ws\ compact convex
subset $K$ of a dual Banach space $E^\ast$, the latter action being
jointly \ws\ continuous. Let $A$ be a nonempty $G$-invariant subset of
$X$ and let $f\colon A\to K$ be an equivariant Lipschitz mapping,
i.e., $f(gx)=g(f(x))$ for every $g\in G$ and $x\in A$. Put
\begin{align*}
 L(f)&=\inf\{\Lip(F): F\colon X\to K,\ F|_A=f\},\\
 L_G(f)&=\inf\{\Lip(F): F\colon X\to K,\ F|_A=f,\
                                      F\text{ is equivariant}\},
\end{align*}
where $\Lip(F)$ denotes the Lipschitz constant of $F$ (we put
$\Lip(F)=\infty$ if $F$ is not Lipschitz) and $\inf\emptyset=\infty$.
Denote by $B_H$ and $S_H$ the closed unit ball and the unit sphere,
respectively, of a normed space $H$.

\begin{mainthm}\label{thm:C}
If $G$ is amenable, then $L_G(f)=L(f)$ for every $X$, $A$, $K$ and
$f$ as above. If $G$ is nonamenable, then $K$ and the action of $G$
on $K$ can be chosen in such a way that
\[
             \sup_{0<L(f)\leq L_G(f)<\infty}
                         \frac{L_G(f)}{L(f)}=\infty
\]
already for $X=B_{L^2(G)}$ and $A=S_{L^2(G)}$ with the left regular
action of $G$.
\end{mainthm}

Equivariant versions of the Kirszbraun--Valentine theorem were proved
by Gu\'eritaud and Kassel \cite[Proposition~3.9]{GK} for amenable
discrete groups acting on the hyperbolic space $\mathbb H^n$ and
by Cavagnari, Savar\'e and Sodini \cite[Theorem~2.11]{CSS} for
arbitrary groups of linear isometries of a separable Hilbert space. Notice that in Theorem~\ref{thm:C} the metric space
$X$ is arbitrary and it may happen that $L(f)>\Lip(f)$. If $G$ is
amenable and acts on $K$ by affine isometries, the equality
$L_G(f)=L(f)$ follows by averaging. Theorem~\ref{thm:A} allows us to
drop the assumption that the isometries of $K$ are affine.

\medskip
\noindent\textbf{Methodology.}
The author's use of invariant measures in this context goes back
to~\cite{Wis16}, where he applied a theorem of Grothendieck on the
norm separability of the supports of Radon measures on weakly compact
sets. The present work grew out of his attempts to remove the
Radon--Nikod\'{y}m assumption in \cite[Theorem~1]{Wis24}. The starting
point was the compactness argument of \cite[Lemma~1]{Wis24}, a version
of which the author had used in the proof of \cite[Theorem~3.1]{Wis20}.

The author discussed Lau's conjecture at length with OpenAI's ChatGPT
(\mbox{GPT-6.2 Astra}), starting with the problem of norm support
mentioned above. His first prompt to \mbox{GPT-6.3 Astra} on the subject was ``Any new ideas regarding Lau's conjecture?''
The reply contained the variance minimization argument used in the
proof of Theorem~\ref{thm:A}. ChatGPT generated the key mathematical
arguments underlying Theorems~\ref{thm:A}--\ref{thm:C} and prepared
the first draft of the manuscript, all with a little orchestration
on the author's part. The author has verified the proofs and takes
full responsibility for the content of the paper.

\section{Invariant measures and fixed points}\label{sec:variance}

Let $K$ be a nonempty compact Hausdorff space and let $S$ act on $K$
in such a way that the mapping $K\ni x\mapsto sx\in K$ is continuous
for each $s\in S$. Denote by $\mathcal B(K)$ the $\sigma$-algebra of
Borel subsets of $K$ and by $\Prob(K)$ the set of all Radon probability
measures on $\mathcal B(K)$. We shall identify $\Prob(K)$ with the
\ws\ compact convex subset of $C(K)^\ast$ consisting of all positive
linear functionals $\mu$ such that $\mu(1)=1$. For $s\in S$ and
$f\in C(K)$ put $_s f(x)=f(sx)$, $x\in K$, and define
$T_s\colon\Prob(K)\to\Prob(K)$ by
\[
           (T_s\mu)(f)=\mu({}_s f)=\int_K f(sx)\,d\mu(x).
\]
Thus $(T_s\mu)(A)=\mu(s^{-1}A)$ for each $A\in\mathcal B(K)$, where
$s^{-1}A=\{x\in K:sx\in A\}$. Notice that $_t({}_s f)={}_{st}f$
and consequently $T_sT_t=T_{st}$. A measure $\mu\in\Prob(K)$ is
$S$-invariant if $T_s\mu=\mu$ for every $s\in S$. Denote the set of
all such measures by $\Prob_S(K)$.

Since $T_s\delta_x=\delta_{sx}$, the existence of a common fixed point
of $S$ in $K$ is equivalent to the existence of a Dirac measure in
$\Prob_S(K)$. We shall be interested in the following condition
\begin{equation*}\tag{M}\label{eq:M}
      \overline{\co}^{\,w^\ast}\{T_s\nu:s\in S\}\cap\Prob_S(K)
                  \ne\emptyset\qquad(\nu\in\Prob(K)).
\end{equation*}
Here and in what follows $\overline{\co}^{\,w^\ast}$ stands for the
\ws\ closed convex hull.

For $y\in K$, $\nu\in\Prob(K)$ and $f\in C(K)$ put
\[
       f_y(s)=f(sy),\qquad
       f_\nu(s)=\int_K f(sx)\,d\nu(x),\qquad s\in S.
\]
In particular, $f_{\delta_y}=f_y$. Suppose that a left translation
invariant subspace $Y$ of $C(S)$ contains all the functions $f_\nu$
and has a LIM $m$. For $\nu\in\Prob(K)$ define a positive linear
functional $P\nu$ on $C(K)$ by
\begin{equation}\label{eq:average}
                    (P\nu)(f)=m(f_\nu),\qquad f\in C(K).
\end{equation}
Since $(P\nu)(1)=1$, it follows from the Riesz representation theorem
that $P\nu\in\Prob(K)$. Furthermore, for every $t\in S$,
\[
   (T_tP\nu)(f)=m(({}_t f)_\nu)=m(L_t f_\nu)=m(f_\nu)=(P\nu)(f)
\]
and hence $P\nu$ is $S$-invariant. Notice also that
\[
              (P\nu)(f)\leq\sup_{s\in S} f_\nu(s)
                         =\sup_{s\in S}(T_s\nu)(f)
\]
for each $f\in C(K)$. By the Hahn--Banach separation theorem,
$P\nu\in\overline{\co}^{\,w^\ast}\{T_s\nu:s\in S\}$. Thus \eqref{eq:M}
is satisfied and $P$ is an affine projection of $\Prob(K)$ onto
$\Prob_S(K)$.

Let $(X,\tau)$ be a locally convex space and let $\N$ be a separating
family of $\tau$-lower semicontinuous seminorms on $X$. We do not
assume that $\N$ determines the topology $\tau$. We shall use the
following theorem.

\begin{theorem}\label{thm:variance}
Let $K$ be a nonempty $\tau$-compact convex subset of $X$ and let
$S\times K\to K$ be an $\N$-nonexpansive action such that the mapping
$x\mapsto sx$ is $\tau$-continuous for every $s\in S$. If condition
\eqref{eq:M} is satisfied, then there is a common fixed point for
$S$ in $K$.
\end{theorem}

\begin{proof}
Adjoining to $\N$ the zero seminorm and all finite maxima of
seminorms from $\N$, we may assume that $0\in\N$ and
$\max\{p,q\}\in\N$ whenever $p,q\in\N$. Fix $p\in\N$ and put
$D=\sup\{p(x-y):x,y\in K\}$. Notice that $D<\infty$. Since
$K=\bigcup_{n=1}^{\infty}\{x\in K:p(x)\leq n\}$ and $p$ is
$\tau$-lower semicontinuous,
it follows from the Baire category theorem that there exist $n$ and
a nonempty relatively $\tau$-open subset $U$ of $K$ such that
$p(x)\leq n$ for every $x\in U$. Fix $a\in U$. Since $K$ is bounded
in $(X,\tau)$ and convex, there is $0<r<1$ such that
$a+r(K-a)\subseteq U$. Hence, for $x,y\in K$,
\[
       rp(x-y)\leq p(a+r(x-a))+p(a+r(y-a))\leq 2n.
\]

Denote by $\mathcal L_p$ the set of all $f\in C(K)$ such that
$\abs{f(x)-f(y)}\leq p(x-y)$ for every $x,y\in K$ and put
\[
  V_p(\mu)=\sup_{f\in\mathcal L_p}\Var_\mu(f),\qquad
  \Var_\mu(f)=\int_K(f-\mu(f))^2\,d\mu=\mu(f^2)-\mu(f)^2.
\]
Since $\abs{f(x)-\mu(f)}\leq D$ for $f\in\mathcal L_p$ and $x\in K$,
$0\leq V_p(\mu)\leq D^2$. Furthermore, $V_p$ is \ws\ lower
semicontinuous as the supremum of a family of \ws\ continuous
functions. By \eqref{eq:M}, $\Prob_S(K)\ne\emptyset$. Since each
$T_s$ is \ws\ continuous, $\Prob_S(K)$ is \ws\ compact and hence
there exists $\mu\in\Prob_S(K)$ such that
\[
              V_p(\mu)=\min_{\lambda\in\Prob_S(K)}V_p(\lambda)=v.
\]

We show that $v=0$. Fix $a\in K$ and $0<t<1$ and let $\nu_t$ be
the image of $\mu$ under the mapping $h_t(x)=(1-t)x+ta$. It follows
from \eqref{eq:M} that there is an $S$-invariant measure
\[
               \mu_t\in\overline{\co}^{\,w^\ast}
                                 \{T_s\nu_t:s\in S\}.
\]
Let $f\in\mathcal L_p$ and, for $s\in S$, put $g_s(x)=f(s(h_t(x)))$.
By nonexpansivity,
\[
    \abs{g_s(x)-g_s(y)}\leq p(h_t(x)-h_t(y))=(1-t)p(x-y)
\]
for $x,y\in K$. Thus $(1-t)^{-1}g_s\in\mathcal L_p$ and consequently
$\Var_\mu(g_s)\leq(1-t)^2v$. On the other hand, since $\mu$ is
$S$-invariant, we have
\begin{align*}
 \abs{\mu(g_s)-\mu(f)}
   &=\abs{\mu(g_s)-\mu({}_s f)}\\
   &\leq\int_K\abs{f(s(h_t(x)))-f(sx)}\,d\mu(x)\\
   &\leq\int_K p(h_t(x)-x)\,d\mu(x)
     =t\int_K p(a-x)\,d\mu(x)\leq tD.
\end{align*}
It follows that
\begin{align*}
 (T_s\nu_t)\big((f-\mu(f))^2\big)
     &=\int_K(g_s-\mu(f))^2\,d\mu\\
     &=\Var_\mu(g_s)+\big(\mu(g_s)-\mu(f)\big)^2\\
     &\leq(1-t)^2v+t^2D^2.
\end{align*}
Notice that the number $\mu(f)$ is the same for all $s\in S$.
Hence the above inequality holds for every convex combination of
the measures $T_s\nu_t$ and, since $(f-\mu(f))^2\in C(K)$, also
for $\mu_t$. We thus obtain
\[
 \Var_{\mu_t}(f)=\min_{c\in\R}\int_K(f-c)^2\,d\mu_t
       \leq\int_K(f-\mu(f))^2\,d\mu_t\leq(1-t)^2v+t^2D^2.
\]
Taking the supremum over $f\in\mathcal L_p$ and using the minimality
of $V_p(\mu)$ we get
\[
              v\leq V_p(\mu_t)\leq(1-t)^2v+t^2D^2
\]
and hence $0\leq v\leq tD^2/(2-t)$ for every $0<t<1$. Thus $v=0$.

For each $p\in\N$ let
\[
             M_p=\{\mu\in\Prob_S(K):V_p(\mu)=0\}.
\]
We have proved that $M_p$ is nonempty and \ws\ compact. Since
$M_{\max\{p,q\}}\subseteq M_p\cap M_q$, there exists
$\lambda\in\bigcap_{p\in\N}M_p$. Let $F=\supp(\lambda)$. Since
each compact subset of $K\setminus F$ can be covered by finitely many
open sets of measure zero and $\lambda$ is a Radon measure,
$\lambda(F)=1$. For each $p\in\N$ and $f\in\mathcal L_p$ we have
\[
                       \int_K(f-\lambda(f))^2\,d\lambda=0
\]
and consequently $f(x)=\lambda(f)$ for every $x\in F$.

Suppose that $x,y\in F$, $x\ne y$, and choose $p\in\N$ such that
$p(x-y)>0$. Separating $x-y$ from the $\tau$-closed absolutely convex
set $\{z\in X:p(z)\leq p(x-y)/2\}$, we obtain a $\tau$-continuous
real linear functional $x^\ast$ such that, after multiplication by a
suitable constant, $\abs{x^\ast(z)}\leq p(z)$ for every $z\in X$ and
$x^\ast(x-y)\ne0$. Here we consider the underlying real space if $X$
is complex. But $x^\ast|_K\in\mathcal L_p$, a contradiction. Thus $F$
consists of a single point $x_0$ and $\lambda=\delta_{x_0}$. Since
$T_s\lambda=\lambda$, $sx_0=x_0$ for every $s\in S$.
\end{proof}

\begin{proof}[Proof of the equivalence of \textup{(i)} and
	\textup{(ii)} in Theorem~\ref{thm:A}]
Suppose that $LUC(S)$ has a LIM and let $K$ be as in \textup{(ii)}.
We show that $f_\nu\in LUC(S)$ for every $\nu\in\Prob(K)$ and
$f\in C(K)$, where $K$ is endowed with the \ws\ topology.

Fix $s_0\in S$ and $\varepsilon>0$. Since the mapping
$(s,x)\mapsto f(sx)-f(s_0x)$ is continuous and vanishes on the
compact set $\{s_0\}\times K$, there is a neighbourhood $U$ of $s_0$
such that $\abs{f(sx)-f(s_0x)}<\varepsilon$ for every $s\in U$ and
$x\in K$. Hence $f_\nu\in C(S)$ and, for $s\in U$,
\begin{align*}
 \norm{L_s f_\nu-L_{s_0}f_\nu}_\infty
 &\leq\sup_{t\in S}\int_K\abs{f(s(tx))-f(s_0(tx))}\,d\nu(x)\\
 &\leq\norm{{}_s f-{}_{s_0}f}_\infty\leq\varepsilon.
\end{align*}
Thus $f_\nu\in LUC(S)$ and it follows from \eqref{eq:average} that
condition \eqref{eq:M} is satisfied. Since the norm in $E^\ast$ is
\ws\ lower semicontinuous, Theorem~\ref{thm:variance} applied to
$\N=\{\norm{\cdot}\}$ yields a fixed point of $S$ in $K$.

For the converse we recall the standard argument (see, e.g.,
\cite[Section~5]{LZ18}). Let $Y=LUC(S)$ and denote by $K$ the set
of all means on $Y$. Then $K$ is a \ws\ compact convex subset of
$Y^\ast$ containing, in particular, all the evaluation functionals.
Put
\begin{equation}\label{eq:translate}
           (sm)(f)=m(L_s f)\qquad(s\in S,\ m\in K,\ f\in Y).
\end{equation}
Notice that $L_s f\in Y$ if $f\in Y$, since $L_t(L_s f)=L_{st}f$
and $t\mapsto st$ is continuous. It follows that \eqref{eq:translate}
defines an action of $S$ on $K$ which is nonexpansive since
$\norm{L_s}\leq1$. If $s_\alpha\to s$ in $S$ and $m_\alpha\to m$
in the \ws\ topology on $K$, then for each $f\in Y$ we have
\[
 \abs{(s_\alpha m_\alpha)(f)-(sm)(f)}
 \leq\norm{L_{s_\alpha}f-L_s f}_\infty+
                \abs{(m_\alpha-m)(L_s f)}\longrightarrow0.
\]
Thus the action is jointly \ws\ continuous and, by \textup{(ii)},
there is $m\in K$ such that $sm=m$ for all $s\in S$, i.e., $m$ is a
LIM on $LUC(S)$.
\end{proof}

Notice that if $S$ is a topological group, then the mappings
$m\mapsto sm$ in \eqref{eq:translate} are isometries since their
inverses are nonexpansive. Thus for topological groups it suffices to
consider actions by isometries in \textup{(ii)}. This gives, in particular, the assertion
concerning discrete groups stated in the introduction. The proof of
\textup{(i)}$\Rightarrow$\textup{(iii)} will be given in
Section~\ref{sec:retr}.

\section{Left reversible semigroups}\label{sec:lr}

We shall first show that under suitable assumptions on $K$ condition
\eqref{eq:M} is satisfied for every left reversible semitopological
semigroup $S$. No convexity assumption on $K$ is needed here.

Recall that a compact Hausdorff space $K$ is \textit{fragmented} by
a pseudometric $d$ if for each nonempty closed subset $F$ of $K$ and
each $\varepsilon>0$ there is a nonempty relatively open subset $U$ of
$F$ such that $\diam_d U<\varepsilon$. Taking first the closure of
$F$ we see that the same is true for every nonempty subset $F$ of
$K$. Consequently, if $K$ is fragmented by $d_1,\ldots,d_n$, then it
is fragmented by $\max\{d_1,\ldots,d_n\}$. It suffices to choose
successively nonempty relatively open subsets $U_i$ of $F$ such that
$U_i\subseteq U_{i-1}$ and $\diam_{d_i} U_i<\varepsilon$,
$i=1,\ldots,n$, where $U_0=F$.

Let $S\times K\to K$ be a separately continuous action. Denote by
$\mathcal A_K$ the closed subalgebra of $C(S)$ generated by all the
functions $f_y$, $y\in K$, $f\in C(K)$. Since
$L_s f_y=({}_s f)_y$, $\mathcal A_K$ is a left translation invariant
subalgebra of $C(S)$ containing the constant functions.

\begin{theorem}\label{thm:avgLR}
Let $S$ be a left reversible semitopological semigroup and let $K$
be a nonempty compact Hausdorff space fragmented by each member of a
separating family $\D$ of lower semicontinuous pseudometrics on $K$.
Suppose that $S\times K\to K$ is a separately continuous action such
that
\[
           d(sx,sy)\leq d(x,y)
                \qquad(d\in\D,\ s\in S,\ x,y\in K).
\]
Then $\mathcal A_K$ has a LIM and $f_\nu\in\mathcal A_K$ for every
$\nu\in\Prob(K)$ and $f\in C(K)$. In particular, condition
\eqref{eq:M} is satisfied.
\end{theorem}

For a similar use of fragmentability in the case of group actions
see \cite[Section~2]{GM}. We need the following lemma which, apart
from the minimality assertion, is due to Lau and Zhang
\cite[Lemma~3.4]{LZ12}.

\begin{lemma}\label{lem:pre}
Let $S$ be a left reversible semitopological semigroup and let
$S\times K\to K$ be a separately continuous action on a nonempty
compact Hausdorff space $K$. Then there exists a minimal nonempty
compact subset $B$ of $K$ satisfying
\begin{equation}\label{eq:reverse}
                       B\subseteq sB\qquad(s\in S).
\end{equation}
\end{lemma}

\begin{proof}
Let $a,b\in S$ and take $c\in\cl{aS}\cap\cl{bS}$. For each $x\in K$
the mapping $s\mapsto sx$ is continuous and hence
\[
             cx\in\cl{aSx}\cap\cl{bSx}\subseteq aK\cap bK,
\]
since $aK$ and $bK$ are compact. Thus $cK\subseteq aK\cap bK$ and,
by compactness, $B_0=\bigcap_{t\in S}tK\ne\emptyset$.

Fix $x\in B_0$ and $s\in S$. Since $x\in stK$ for each $t\in S$,
the sets $s^{-1}\{x\}\cap tK$, $t\in S$, are nonempty and compact.
It follows from the first part of the proof that they have the finite
intersection property. Hence
\[
         s^{-1}\{x\}\cap B_0
          =\bigcap_{t\in S}\big(s^{-1}\{x\}\cap tK\big)\ne\emptyset
\]
and consequently $B_0\subseteq sB_0$.

Let $\{B_\alpha\}$ be a chain of nonempty compact subsets of $K$
satisfying \eqref{eq:reverse} and put $B=\bigcap_\alpha B_\alpha$.
By compactness, $B\ne\emptyset$ and if $x\in B$, then
$\{s^{-1}\{x\}\cap B_\alpha\}$ is a chain of nonempty compact sets
for each $s\in S$. Thus $B\subseteq sB$ and the result follows from
the Kuratowski--Zorn lemma.
\end{proof}

In \cite[Lemma~1]{Wis24} and \cite[Lemma~3.2]{Wis26} the existence of
an invariant measure was used to prove that a certain minimal set is
totally bounded (see also \cite[Lemma~1]{Bartoszek} and
\cite[Theorem~3.1]{Wis20}). Here we shall first prove that $B$ is
totally bounded and then show that there exists an invariant measure
on $B$. Notice that at this stage we do not even know whether
$sB\subseteq B$ for $s\in S$.

\begin{lemma}\label{lem:cover}
Under the assumptions of Theorem~\ref{thm:avgLR}, let $B$ be as in
Lemma~\ref{lem:pre}. Then $B$ is totally bounded with respect to
each $d\in\D$.
\end{lemma}

\begin{proof}
Fix $d\in\D$ and $\varepsilon>0$. Denote by $\mathcal U$ the family
of all relatively open subsets of $B$ which can be covered by finitely
many subsets of $B$ of $d$-diameter less than $\varepsilon$. Put
\[
                 B_0=B\setminus\bigcup_{U\in\mathcal U}U.
\]
Since $K$ is fragmented by $d$, there is a nonempty set in
$\mathcal U$ and hence $B_0$ is a proper compact subset of $B$.

We show that $B_0\subseteq sB_0$ for every $s\in S$. Suppose, on the
contrary, that there exist $s\in S$ and $x\in B_0$ such that
$x\notin sB_0$. Since $B\subseteq sB$, we have
\[
        \emptyset\ne s^{-1}\{x\}\cap B\subseteq B\setminus B_0.
\]
By compactness, there are $U_1,\ldots,U_n\in\mathcal U$ such that
\[
              s^{-1}\{x\}\cap B\subseteq\bigcup_{i=1}^nU_i=U.
\]
Put
\[
                       V=B\setminus s(B\setminus U).
\]
Then $V$ is a relatively open neighbourhood of $x$ in $B$ since
$s(B\setminus U)$ is compact and $x\notin s(B\setminus U)$.
If $y\in V$, then $y=sz$ for some $z\in B$ and necessarily $z\in U$.
Thus $V\subseteq sU$. Since $U\in\mathcal U$, we can cover $U$ by
finitely many subsets $A_1,\ldots,A_k$ of $B$ of $d$-diameter less
than $\varepsilon$.
Then $V=\bigcup_{i=1}^k(V\cap sA_i)$ and, by nonexpansivity,
\[
      \diam_d(V\cap sA_i)\leq\diam_d A_i<\varepsilon
\]
whenever $V\cap sA_i\ne\emptyset$. Thus $V\in\mathcal U$, a
contradiction since $x\in B_0$.

By the minimality of $B$, $B_0=\emptyset$. Hence $\mathcal U$ is an
open cover of $B$ and the result follows by taking a finite subcover.
\end{proof}

\begin{lemma}\label{lem:isometry}
Let $B$ be as in Lemma~\ref{lem:cover}. Then $sB=B$ for every $s\in S$
and
\[
          d(sx,sy)=d(x,y)\qquad(x,y\in B,\ s\in S,\ d\in\D).
\]
Furthermore, there exists an $S$-invariant Radon probability measure
on $B$.
\end{lemma}

\begin{proof}
We may assume that $\D$ contains the zero pseudometric and is closed
under taking finite maxima. Fix $s\in S$ and $x,y\in B$. Since
$B\subseteq sB$, there exist sequences $\{x_n\}$, $\{y_n\}$ in $B$
such that $x_0=x$, $y_0=y$ and
\[
                 sx_{n+1}=x_n,\qquad sy_{n+1}=y_n
                    \qquad(n=0,1,\ldots).
\]
Let $d\in\D$ and $\varepsilon>0$. It follows from
Lemma~\ref{lem:cover}, applied to both coordinates of $(x_n,y_n)$,
that there are $n>k\geq0$ such that $d(x_n,x_k)<\varepsilon$ and
$d(y_n,y_k)<\varepsilon$. Applying $s^{k+1}$ we get
\begin{equation}\label{eq:back}
            d(x_{n-k-1},sx)<\varepsilon,\qquad
            d(y_{n-k-1},sy)<\varepsilon.
\end{equation}

We claim that $sx\in B$. Otherwise, since $\D$ separates the points
of $K$ and each $d\in\D$ is lower semicontinuous, the sets
\[
            \{z\in B:d(z,sx)>\delta\},\qquad d\in\D,\ \delta>0,
\]
would form an open cover of $B$. Taking a finite subcover, the
maximum of the corresponding pseudometrics and the minimum of the
numbers $\delta$, we obtain $d_0\in\D$ and $\delta_0>0$ such that
$d_0(z,sx)>\delta_0$ for every $z\in B$, which contradicts
\eqref{eq:back}. Thus $sB\subseteq B$ and consequently $sB=B$.
Furthermore, putting $j=n-k-1$ in \eqref{eq:back}, we have
\[
 d(x,y)\leq d(x_j,y_j)\leq d(sx,sy)+2\varepsilon
                         \leq d(x,y)+2\varepsilon.
\]
Since $\varepsilon>0$ is arbitrary, $d(sx,sy)=d(x,y)$.

Let us notice that the topology on $B$ coincides with the topology
determined by $\D$. Indeed, fix $x\in B$, $d\in\D$ and
$\varepsilon>0$ and cover $B$ by finitely many closed $d$-balls of
radius $\varepsilon/3$. The complement in $B$ of the union of those
balls which do not contain $x$ is an open neighbourhood of $x$
contained in $\{y\in B:d(x,y)<\varepsilon\}$. Thus the identity
mapping of $B$ onto $(B,\D)$ is continuous and hence a homeomorphism
by compactness.

It follows that the group of mappings of $B$ onto itself generated by
the restrictions $s|_B$, $s\in S$, is equicontinuous. By the
Arzel\`a--Ascoli theorem its closure $G$ in the topology of uniform
convergence is compact. It is also a group. Indeed, if a net
$\{g_\alpha\}$ of elements of the above group converges uniformly to
$g$, then a subnet of $\{g_\alpha^{-1}\}$ converges uniformly to some
$h\in G$ and $gh=hg=\mathrm{id}_B$. Since composition is continuous,
the graph of inversion is closed and hence, by compactness, inversion
is continuous. Now let $m$ be the normalized Haar measure on $G$ and
fix $x\in B$. The image of $m$ under the mapping $G\ni g\mapsto gx\in B$
is the desired $S$-invariant measure.
\end{proof}

\begin{proof}[Proof of Theorem~\ref{thm:avgLR}]
Let $Z$ be the closure of $\{(sx)_{x\in K}:s\in S\}$ in the product
space $K^K$. By Tychonoff's theorem, $Z$ is compact. Define an action
of $S$ on $Z$ by
\[
                    (su)(x)=s(u(x))\qquad(u\in Z,\ x\in K).
\]
Indeed, if $s_\alpha x\to u(x)$ for every $x\in K$, then
$(ss_\alpha)x\to s(u(x))$ for every $x\in K$ and consequently
$su\in Z$. The separate continuity of the action follows from that of
the mappings $(s,u)\mapsto s(u(x))$, $x\in K$. For $x\in K$ and
$d\in\D$ put
\[
                d_x(u,v)=d(u(x),v(x))\qquad(u,v\in Z).
\]
The pseudometrics $d_x$ are lower semicontinuous, separate the points
of $Z$ and $d_x(su,sv)\leq d_x(u,v)$ for every $s\in S$. Furthermore,
$Z$ is fragmented by each $d_x$. Indeed, if $F$ is a nonempty closed
subset of $Z$, then $F(x)=\{u(x):u\in F\}$ is compact. Given
$\varepsilon>0$, there exists a nonempty relatively open subset $U$
of $F(x)$ of $d$-diameter less than $\varepsilon$. Then
$\{u\in F:u(x)\in U\}$ is a nonempty relatively open subset of $F$
of $d_x$-diameter less than $\varepsilon$. It follows from
Lemma~\ref{lem:isometry} applied to $Z$ that there is an $S$-invariant
Radon probability measure $\lambda$ on $Z$.

For $\varphi\in C(Z)$ put
\[
             \widehat\varphi(s)=\varphi((sx)_{x\in K}),\qquad s\in S.
\]
The mapping $\varphi\mapsto\widehat\varphi$ is an isometry of $C(Z)$
into $C(S)$. Since the functions $u\mapsto f(u(y))$, $f\in C(K)$,
$y\in K$, separate the points of $Z$ and their images are just the
functions $f_y$, it follows from the Stone--Weierstrass theorem that
the range of this mapping is $\mathcal A_K$. Put
\[
                m(\widehat\varphi)=\int_Z\varphi(u)\,d\lambda(u).
\]
Since $L_s\widehat\varphi=\widehat{{}_s\varphi}$ and $\lambda$ is
$S$-invariant, $m$ is a LIM on $\mathcal A_K$.

It remains to show that $f_\nu\in\mathcal A_K$ for each
$\nu\in\Prob(K)$ and $f\in C(K)$. Notice that the mappings $u\in Z$
need not be continuous on $K$. We shall show directly that $f_\nu$
is a uniform limit of convex combinations of the functions $f_y$,
$y\in K$.

As before, we may assume that $0\in\D$ and that $\D$ is closed under
finite maxima. Fix $\varepsilon>0$. There exist $d\in\D$ and $r>0$ such that
\begin{equation}\label{eq:uniform}
       d(x,y)<r\quad\Longrightarrow\quad
       \abs{f(sx)-f(sy)}<\varepsilon\quad\text{for every }s\in S.
\end{equation}
If the compact set
\[
           \{(x,y)\in K\times K:\abs{f(x)-f(y)}\geq\varepsilon\}
\]
is empty, we can take $d=0$ and $r=1$. Otherwise cover it by finitely
many open sets of the form $\{(x,y):d_i(x,y)>r_i\}$, $d_i\in\D$,
$r_i>0$. Putting $d=\max_i d_i$ and $r=\min_i r_i$, we have
$\abs{f(x)-f(y)}<\varepsilon$ whenever $d(x,y)<r$. Now
\eqref{eq:uniform} follows from nonexpansivity.

We claim that there exists a sequence of closed $d$-balls $B_n$ of
radius $r/3$ such that $\nu(\bigcup_{n=1}^\infty B_n)=1$. Indeed,
let $\alpha$ be the supremum of the measures of all countable unions
of such balls. Taking the union of a sequence of sets whose measures
converge to $\alpha$, we obtain a countable union $A$ of closed
$d$-balls of radius $r/3$ such that $\nu(A)=\alpha$. Suppose that
$\alpha<1$ and put $\mu(E)=\nu(E\setminus A)$, $E\in\mathcal B(K)$.
Then $\mu$ is a nonzero Radon measure. Since $K$ is fragmented by
$d$, there is a nonempty relatively open subset $U$ of $\supp(\mu)$
of $d$-diameter less than $r/3$. Hence $\mu(U)>0$ and, taking a closed
$d$-ball $B$ of radius $r/3$ with centre in $U$, we get
\[
               \nu(A\cup B)=\nu(A)+\mu(B)\geq\alpha+\mu(U)>\alpha,
\]
a contradiction.

Choose $n$ such that $\nu(\bigcup_{i=1}^n B_i)>1-\varepsilon$ and put
\[
       A_i=B_i\setminus\bigcup_{j<i}B_j\quad(1\leq i\leq n),
       \qquad A_0=K\setminus\bigcup_{i=1}^n B_i.
\]
Choose $y_i\in A_i$ if $A_i\ne\emptyset$ and any $y_i\in K$ otherwise.
It follows from \eqref{eq:uniform} that for every $s\in S$,
\begin{align*}
 \left|f_\nu(s)-\sum_{i=0}^n\nu(A_i)f_{y_i}(s)\right|
 &\leq\sum_{i=0}^n\int_{A_i}\abs{f(sx)-f(sy_i)}\,d\nu(x)\\
 &\leq 2\norm{f}_\infty\nu(A_0)+\varepsilon\sum_{i=1}^n\nu(A_i)\\
 &\leq(2\norm{f}_\infty+1)\varepsilon.
\end{align*}
Thus $f_\nu\in\mathcal A_K$. Applying \eqref{eq:average} we obtain
\eqref{eq:M}, which completes the proof.
\end{proof}

Combining Theorems~\ref{thm:variance} and~\ref{thm:avgLR} we obtain
the fixed point assertion of the following theorem. The proof of the
second assertion will be given in Section~\ref{sec:retr}.

\begin{theorem}\label{thm:frag}
Let $S$ be a left reversible semitopological semigroup, $(X,\tau)$ a
locally convex space and $\N$ a separating family of $\tau$-lower
semicontinuous seminorms on $X$. Suppose that $K$ is a nonempty
$\tau$-compact convex subset of $X$ fragmented by each of the
pseudometrics $d_p(x,y)=p(x-y)$, $p\in\N$. If $S\times K\to K$ is
an $\N$-nonexpansive and separately $\tau$-continuous action, then
there is a fixed point of $S$ in $K$. Moreover, $\Fix(S)$ is an
$\N$-nonexpansive retract of $K$.
\end{theorem}

\begin{remark}\label{rem:center}
For the fixed point assertion alone one can pass directly from
Lemma~\ref{lem:cover} to DeMarr's argument~\cite{DeMarr}.
It follows from the Kuratowski--Zorn lemma that there exists a minimal
nonempty $\tau$-compact convex $S$-invariant subset $C$ of $K$. Let
$B$ be a minimal nonempty $\tau$-compact subset of $C$ such that
$B\subseteq sB$ for every $s\in S$ (see Lemma~\ref{lem:pre}).

Suppose that $B$ contains at least two points and choose $p\in\N$
such that $D=\diam_{d_p}B>0$. By Lemma~\ref{lem:cover}, $D<\infty$
and there is a finite $D/2$-net $\{x_1,\ldots,x_n\}$ in $B$ with
respect to $d_p$. Following DeMarr \cite{DeMarr}, put
$u=\frac1n\sum_{i=1}^n x_i$. Then $u\in C$ and for every $y\in B$,
\[
       p(u-y)\leq\frac1n\sum_{i=1}^n p(x_i-y)
            \leq\frac1n\left(\frac D2+(n-1)D\right)<D.
\]
Thus $r_0=\sup\{p(u-y):y\in B\}<D$ and
\[
            C_0=\{x\in C:p(x-y)\leq r_0\text{ for every }y\in B\}
\]
is a $\tau$-compact convex subset of $C$ containing $u$. Since
$r_0<D$, $B\not\subseteq C_0$ and hence $C_0\ne C$. Let $x\in C_0$,
$s\in S$ and $y\in B$. Since $B\subseteq sB$, there exists $z\in B$
such that $sz=y$ and hence
\[
                  p(sx-y)=p(sx-sz)\leq p(x-z)\leq r_0.
\]
Consequently $sC_0\subseteq C_0$ for every $s\in S$, which contradicts
the minimality of $C$. Thus $B$ consists of a single point $x$ and
$sx=x$ for every $s\in S$.
\end{remark}

\begin{proof}[Deduction of Theorem~\ref{thm:B} from Theorem~\ref{thm:frag}]
Let $p\in\N$. Since $p$ is $\tau$-continuous, it is weakly lower
semicontinuous. Furthermore, by a result of Megrelishvili
\cite[Proposition~3.5]{Meg} (see also \cite[Lemma~1.1]{GM}), every
weakly compact subset of $X$ is fragmented by $d_p$.

To see how the latter assertion follows from the corresponding result
in Banach spaces, let $X_p$ be the completion of the normed space
$X/\ker p$ and let $\pi_p\colon X\to X_p$ be the canonical mapping.
Then $\pi_p$ is weak-to-weak continuous and
$\norm{\pi_p x-\pi_p y}=p(x-y)$ for every $x,y\in X$. Let $F$ be
a nonempty weakly closed subset of $K$ and fix $\varepsilon>0$.
Since $\pi_p(F)$ is a weakly compact subset of $X_p$, there exists
a nonempty relatively weakly open subset $U$ of $\pi_p(F)$ of norm
diameter less than $\varepsilon$. Then $F\cap\pi_p^{-1}(U)$ is a
nonempty relatively weakly open subset of $F$ of $d_p$-diameter less
than $\varepsilon$. Now Theorem~\ref{thm:frag}, applied to $X$ endowed
with the weak topology, gives the desired conclusion.
\end{proof}

In the case of the \ws\ topology we obtain the following counterpart
of \cite[Theorem~1]{Wis24} for left reversible semigroups.

\begin{corollary}\label{cor:rnp}
Let $S$ be a left reversible semitopological semigroup and let $K$
be a nonempty \ws\ compact convex subset of a dual Banach space.
Suppose that $K$ has the Radon--Nikod\'{y}m property. If $S\times K\to K$
is a nonexpansive and separately \ws\ continuous action, then there is
a fixed point of $S$ in $K$. Moreover, $\Fix(S)$ is a nonexpansive
retract of $K$.
\end{corollary}

\begin{proof}
If $F$ is a nonempty \ws\ closed subset of $K$, then the identity
mapping $\mathrm{id}\colon(F,\mathrm{weak}^\ast)\to(F,\norm{\cdot})$
has a point of continuity (see, e.g., \cite[Theorem~4.2.13]{Bourgin}).
Hence $K$ endowed with the \ws\ topology is fragmented by the norm
and the result follows from Theorem~\ref{thm:frag}.
\end{proof}

Similarly, let $X'$ be the dual of a locally convex space $X$ and
consider on $X'$ the family of seminorms
\[
              p_D(x')=\sup\{\abs{x'(x)}:x\in D\},
\]
where $D$ runs over all nonempty bounded subsets of $X$. Since the
seminorms $p_D$ are $\sigma(X',X)$-lower semicontinuous,
Theorem~\ref{thm:frag} applies to a nonempty $\sigma(X',X)$-compact
convex subset $K$ of $X'$ provided $K$ is fragmented by each
$d_{p_D}$. This is the case, for instance, if $X$ is a Namioka--Phelps
space and $K$ is equicontinuous (see \cite[Definition~1.10]{GM}).

Notice that the assumption concerning the Radon--Nikod\'{y}m property
in Corollary~\ref{cor:rnp} cannot be omitted. Indeed, every discrete
group $G$ is left reversible and $LUC(G)=\ell^\infty(G)$. If $G$ is
nonamenable, \eqref{eq:translate} gives an action by \ws\ continuous
affine isometries on the set of means on $\ell^\infty(G)$ without a
common fixed point.

\section{Nonexpansive retractions and weakly almost periodic functions}
\label{sec:retr}

Recall that a subset $F$ of $K$ is a nonexpansive retract of $K$ if
there exists a nonexpansive mapping $R\colon K\to F$ such that $Rx=x$
for every $x\in F$. To prove the assertions concerning nonexpansive
retractions we shall use an argument similar to that of Bruck
\cite{Bruck}. We start with a simple observation which will also be
useful in the proof of Theorem~\ref{thm:C}.

\begin{lemma}\label{lem:maps}
Let $I$ be a nonempty set and $K$ a nonempty \ws\ compact subset of
the dual $E^\ast$ of a Banach space $E$. Under the natural
identification
\[
                 \ell^\infty(I,E^\ast)=\ell^1(I,E)^\ast
\]
the \ws\ topology on $K^I$ coincides with the topology of pointwise
\ws\ convergence. In particular, $K^I$ is \ws\ compact.
\end{lemma}

\begin{proof}
Since $K$ is norm bounded, $K^I\subseteq\ell^\infty(I,E^\ast)$ and
the duality is given by
\[
             \langle F,u\rangle=\sum_{i\in I}\langle F(i),u_i\rangle,
             \qquad u=(u_i)_{i\in I}\in\ell^1(I,E).
\]
Taking $u$ with only one nonzero coordinate we see that \ws\
convergence implies pointwise \ws\ convergence. Conversely, for every
$u\in\ell^1(I,E)$ the above sum is the uniform limit on $K^I$ of its
finite partial sums since, for each finite subset $J$ of $I$,
\[
       \left|\sum_{i\notin J}\langle F(i),u_i\rangle\right|
       \leq\sup_{x^\ast\in K}\norm{x^\ast}
                                  \sum_{i\notin J}\norm{u_i}.
\]
Thus $F\mapsto\langle F,u\rangle$ is continuous in the product topology.
Now the last assertion follows from Tychonoff's theorem.
\end{proof}

\begin{proof}[Completion of the proofs of Theorems~\ref{thm:A} and~\ref{thm:frag}]
Let $F=\Fix(S)$. We have already proved that $F\ne\emptyset$ in
both cases. Denote by $\mathcal R$ the family of all $\N$-nonexpansive
mappings $R\colon K\to K$ such that $Rx=x$ for every $x\in F$, where
in the case of Theorem~\ref{thm:A} we put $\N=\{\norm{\cdot}\}$.
Then $\mathcal R$ is convex and contains the identity mapping.
If a net $\{R_\alpha\}$ in $\mathcal R$ converges
pointwise to $R\in K^K$ in the topology under consideration, then
$Rx=x$ for every $x\in F$ and
\[
       p(Rx-Ry)\leq\liminf_\alpha p(R_\alpha x-R_\alpha y)
                              \leq p(x-y)
\]
for each $p\in\N$ and $x,y\in K$. Thus $\mathcal R$ is a closed
subset of $K^K$ and consequently is compact. Put
\[
                   (sR)x=s(Rx),\qquad s\in S,\ R\in\mathcal R,\ x\in K.
\]
Since $s$ is $\N$-nonexpansive and $s(Rx)=sx=x$ for $x\in F$,
$sR\in\mathcal R$.

In the case of Theorem~\ref{thm:A}, it follows from
Lemma~\ref{lem:maps} that $\mathcal R$ is a \ws\ compact convex subset
of $\ell^1(K,E)^\ast$. Since the mapping $(s,R)\mapsto s(Rx)$ is
jointly \ws\ continuous for each $x\in K$ and
\[
     \norm{sR_1-sR_2}_\infty
        =\sup_{x\in K}\norm{s(R_1x)-s(R_2x)}
        \leq\norm{R_1-R_2}_\infty,
\]
we can apply the implication \textup{(i)}$\Rightarrow$\textup{(ii)}
of Theorem~\ref{thm:A} to the action of $S$ on $\mathcal R$.

In the case of Theorem~\ref{thm:frag}, consider the space $X^K$ with
the product topology $\tau^K$ and the family of seminorms
\[
               q_{x,p}(R)=p(Rx),\qquad x\in K,\ p\in\N.
\]
These seminorms are $\tau^K$-lower semicontinuous and separate the
points of $X^K$. The action of $S$ on $\mathcal R$ is separately
continuous and nonexpansive with respect to each $q_{x,p}$. As in
the proof of Theorem~\ref{thm:avgLR}, considering the projections
$R\mapsto Rx$, we see that $\mathcal R$ is fragmented by each of
the pseudometrics $(R_1,R_2)\mapsto p(R_1x-R_2x)$. Hence the first
part of Theorem~\ref{thm:frag} applies to $\mathcal R$.

In either case there exists $R\in\mathcal R$ such that $sR=R$ for
every $s\in S$. Hence $s(Rx)=Rx$ for every $s\in S$ and $x\in K$,
i.e., $R(K)\subseteq F$. Since $Rx=x$ for $x\in F$, $R$ is the
desired nonexpansive retraction of $K$ onto $F$. This proves also
\textup{(i)}$\Rightarrow$\textup{(iii)} in Theorem~\ref{thm:A} and
\textup{(iii)}$\Rightarrow$\textup{(ii)} is obvious.
\end{proof}

Recall that a function $f\in C(S)$ is called \textit{weakly almost
periodic} if the set $\{L_s f:s\in S\}$ is relatively weakly compact
in $C(S)$. Denote by $WAP(S)$ the space of all weakly almost periodic
functions on $S$. A classical theorem of Ryll-Nardzewski \cite{RN}
asserts that $WAP(G)$ has an invariant mean for every group $G$.
Recently, Salame \cite{Salame} proved that $WAP(S)$ has a LIM for
several classes of left reversible semitopological semigroups, in
particular, for separable ones. We have the following consequence of
Theorem~\ref{thm:B}.

\begin{corollary}\label{cor:wap}
If $S$ is a left reversible semitopological semigroup, then
$WAP(S)$ has a LIM.
\end{corollary}

\begin{proof}
It follows from \cite[Theorem~3.6]{Wis26} that $WAP(S)$ has a LIM
if and only if $S$ has the fixed point property stated in
Theorem~\ref{thm:B} with the additional assumption that the action
is weakly quasi-equicontinuous, i.e., every mapping in the closure
of $\{x\mapsto sx:s\in S\}$ in the topology of pointwise weak
convergence is weakly continuous. Now the result follows from
Theorem~\ref{thm:B}.
\end{proof}

\section{Equivariant extensions of Lipschitz mappings}\label{sec:ext}

\begin{proof}[Proof of Theorem~\ref{thm:C}]
Suppose first that $G$ is amenable and let $X$, $A$, $K$ and $f$ be
as in the introduction. Assume that $f$ admits an extension to $X$
with Lipschitz constant $L<\infty$ and put
\[
       \ext_L=\{F\colon X\to K:F|_A=f,\ \Lip(F)\leq L\}.
\]
Then $\ext_L$ is nonempty and convex. By the \ws\ lower
semicontinuity of the norm in $E^\ast$, the inequalities
\[
                   \norm{F(x)-F(y)}\leq Ld(x,y),\qquad x,y\in X,
\]
are preserved under pointwise \ws\ convergence. Thus $\ext_L$ is a
\ws\ compact convex subset of $\ell^1(X,E)^\ast$ by
Lemma~\ref{lem:maps}. Define an action of $G$ on $\ext_L$ by
\begin{equation}\label{eq:conj}
                   (gF)(x)=g(F(g^{-1}x)),\qquad x\in X.
\end{equation}
Notice that if $x\in A$, then $g^{-1}x\in A$ and hence
\[
                  (gF)(x)=g(f(g^{-1}x))=f(x).
\]
Furthermore, since $G$ acts by isometries on both $X$ and $K$,
$\Lip(gF)=\Lip(F)$ and $\norm{gF_1-gF_2}_\infty=\norm{F_1-F_2}_\infty$
for all $g\in G$ and $F,F_1,F_2\in\ext_L$.

We show that the action \eqref{eq:conj} is jointly \ws\ continuous.
Suppose that $g_\alpha\to g$ in $G$ and $F_\alpha\to F$ in the \ws\
topology on $\ext_L$. Fix $x\in X$. Since
\[
   \norm{F_\alpha(g_\alpha^{-1}x)-F_\alpha(g^{-1}x)}
                 \leq Ld(g_\alpha^{-1}x,g^{-1}x)\longrightarrow0
\]
and $\wlim_\alpha F_\alpha(g^{-1}x)=F(g^{-1}x)$,
we have
\[
             \wlim_\alpha
                      F_\alpha(g_\alpha^{-1}x)=F(g^{-1}x).
\]
It follows from the joint \ws\ continuity of the action of $G$ on $K$
that
\[
       \wlim_\alpha
          g_\alpha(F_\alpha(g_\alpha^{-1}x))=g(F(g^{-1}x)).
\]
Since $x\in X$ was arbitrary, Lemma~\ref{lem:maps} yields the assertion.

By Theorem~\ref{thm:A}, there exists $F\in\ext_L$ such that $gF=F$
for every $g\in G$. But this means that $F(gx)=g(F(x))$ for every
$g\in G$ and $x\in X$. If $L(f)<\infty$, then
\[
              \ext_{L(f)}=\bigcap_{n=1}^\infty\ext_{L(f)+1/n}
                         \ne\emptyset
\]
by compactness. Taking $L=L(f)$ we obtain an equivariant extension
of $f$ with the smallest possible Lipschitz constant. Thus
$L_G(f)=L(f)$. If $L(f)=\infty$, the equality is obvious.

Suppose now that $G$ is nonamenable. Let $H=L^2(G)$ with respect to
a left Haar measure $ds$ and let $G$ act on $H$ by the left regular
representation
\[
                    (gu)(s)=u(g^{-1}s),\qquad u\in H.
\]
This is a continuous action by isometries. Notice that if $F$ is an
equivariant mapping of $B_H$ into $K$, then $F(0)$ is necessarily a
fixed point of $G$ in $K$. We shall choose $K$ in such a way that
$G$ has only one fixed point in $K$ and there are orbits of arbitrarily
small diameter compared with their distance from this point.

Let $Y=LUC(G)$ and put
\begin{equation}\label{eq:parabola}
  K=\{(\mu,t)\in Y^\ast\oplus_\infty\R:
           \mu\geq0,\ t\geq0,\ t^2\leq\mu(1)\leq1\}.
\end{equation}
Recall that $Y^\ast\oplus_\infty\R=(Y\oplus_1\R)^\ast$ and
$\norm{(\mu,t)}=\max\{\norm{\mu},\abs{t}\}$. Since $\norm{\mu}=\mu(1)$
for every positive functional $\mu\in Y^\ast$, $K$ is a \ws\ closed
subset of the closed unit ball of $(Y\oplus_1\R)^\ast$ and hence is
\ws\ compact. The convexity of $K$ follows from the convexity of the
function $t\mapsto t^2$.

Put $g(\mu,t)=(g\mu,t)$, where $(g\mu)(h)=\mu(L_g h)$ for $h\in Y$.
As in the proof of Theorem~\ref{thm:A}, we obtain a jointly \ws\
continuous action of $G$ on $K$ by isometries. We claim that
\begin{equation}\label{eq:zerofix}
                        \Fix(G)=\{(0,0)\}.
\end{equation}
Indeed, if $(\mu,t)\in\Fix(G)$ and $\mu\ne0$, then $\mu/\mu(1)$ is a
LIM on $LUC(G)$, a contradiction. Thus $\mu=0$ and, by
\eqref{eq:parabola}, $t=0$.

For $u\in H$ define a positive linear functional $\nu_u$ on $Y$ by
\[
              \nu_u(h)=\int_G h(s)\abs{u(s)}^2\,ds,\qquad h\in Y.
\]
Then $\norm{\nu_u}=\nu_u(1)=\norm{u}_2^2$ and
\[
 \nu_{gu}(h)=\int_G h(s)\abs{u(g^{-1}s)}^2\,ds
            =\int_G h(gs)\abs{u(s)}^2\,ds=(g\nu_u)(h).
\]
Furthermore, by the Cauchy--Schwarz inequality,
\begin{equation}\label{eq:squares}
\begin{aligned}
 \norm{\nu_u-\nu_v}
 &\leq\int_G\big|\abs{u(s)}^2-\abs{v(s)}^2\big|\,ds\\
 &\leq\int_G\big(\abs{u(s)}+\abs{v(s)}\big)\abs{u(s)-v(s)}\,ds\\
 &\leq(\norm{u}_2+\norm{v}_2)\norm{u-v}_2.
\end{aligned}
\end{equation}

Fix $0<\varepsilon\leq1/2$ and define $f_\varepsilon\colon S_H\to K$
by
\[
                f_\varepsilon(u)=(\varepsilon^2\nu_u,\varepsilon).
\]
Since $\nu_{gu}=g\nu_u$, $f_\varepsilon$ is equivariant and
\eqref{eq:squares} yields $\Lip(f_\varepsilon)\leq2\varepsilon^2$.
On the other hand, if $F\colon B_H\to K$ is an equivariant extension
of $f_\varepsilon$, then, by \eqref{eq:zerofix}, $F(0)=(0,0)$ and
hence
\[
          \norm{F(u)-F(0)}=\norm{f_\varepsilon(u)}
                 =\varepsilon\qquad(u\in S_H).
\]
Thus $L_G(f_\varepsilon)\geq\varepsilon$. To see that equality holds,
put
\[
       F_\varepsilon^G(u)=(\varepsilon^2\nu_u,\varepsilon\norm{u}_2),
                         \qquad u\in B_H.
\]
Since $\varepsilon^2\nu_u(1)=(\varepsilon\norm{u}_2)^2$,
$F_\varepsilon^G(u)\in K$. Thus $F_\varepsilon^G$ is an
equivariant extension of $f_\varepsilon$ and, by \eqref{eq:squares},
\[
          \Lip(F_\varepsilon^G)\leq
                  \max\{2\varepsilon^2,\varepsilon\}=\varepsilon.
\]
Consequently,
\begin{equation}\label{eq:equicost}
                       L_G(f_\varepsilon)=\varepsilon.
\end{equation}

If we drop the assumption of equivariance, we can extend $f_\varepsilon$
to $B_H$ leaving the second coordinate unchanged. Indeed, let $\delta_e$
be the evaluation functional at the identity of $G$ and put
\[
 F_\varepsilon(u)=
 \big(\varepsilon^2(\nu_u+(1-\norm{u}_2^2)\delta_e),\varepsilon\big),
                       \qquad u\in B_H.
\]
Notice that $\nu_u+(1-\norm{u}_2^2)\delta_e$ is a mean on $Y$ and
hence $F_\varepsilon(u)\in K$ for every $u\in B_H$. Furthermore,
$F_\varepsilon|_{S_H}=f_\varepsilon$ and, for $u,v\in B_H$,
\begin{align*}
 \norm{F_\varepsilon(u)-F_\varepsilon(v)}
 &\leq\varepsilon^2\big(\norm{\nu_u-\nu_v}
                       +\big|\norm{u}_2^2-\norm{v}_2^2\big|\big)\\
 &\leq 4\varepsilon^2\norm{u-v}_2.
\end{align*}
Thus $L(f_\varepsilon)\leq4\varepsilon^2$. Since $f_\varepsilon$
is equivariant, it cannot be constant in view of \eqref{eq:zerofix}.
Hence $L(f_\varepsilon)\geq\Lip(f_\varepsilon)>0$ and it follows
from \eqref{eq:equicost} that
\[
        \frac{L_G(f_\varepsilon)}{L(f_\varepsilon)}
            \geq\frac1{4\varepsilon}\longrightarrow\infty
                      \qquad\text{as }\varepsilon\to0.
\]
Here both $K$ and the action of $G$ on $K$ are the same for all
$\varepsilon$.
\end{proof}

\end{document}